\documentclass[12pt,reqno]{amsart}
\usepackage{amsmath,amssymb,amsthm} 
\usepackage{graphicx} 
\usepackage{geometry} 
\usepackage{amsfonts,amsthm,amsmath} 
\usepackage{amssymb,mathrsfs,mathdots,latexsym} 
\usepackage[square,numbers,sort&compress]{natbib} 
\usepackage{array} 
\usepackage[colorlinks]{hyperref} 
\usepackage{booktabs} 
\usepackage{enumitem} 
\usepackage{subcaption} 
\usepackage{xcolor} 
\usepackage{microtype} 
\usepackage{algorithm} 
\usepackage{algorithmic} 
\usepackage{multicol} 
\usepackage{caption} 

\counterwithout{algorithm}{section}

\theoremstyle{plain}
\newtheorem{theorem}{Theorem}[section]
\newtheorem*{theorem*}{Theorem}
\newtheorem{corollary}[theorem]{Corollary}
\newtheorem{lemma}[theorem]{Lemma}
\newtheorem{proposition}[theorem]{Proposition}
\theoremstyle{definition}
\newtheorem{example}[theorem]{Example}
\numberwithin{equation}{section}

\theoremstyle{remark}

\newtheorem{remark}[theorem]{Remark}

\usepackage{marvosym}

 \def\C{\mathbb C}

\def\wtilde{\widetilde} \def\what{\widehat}

\newcommand{\coloneqq}{\mathrel{\mathop:}=}

\newcommand{\R}{\mathbb{R}}

\begin{document}

\title{Stability characterizations of regular matrix polynomials via finite Hankel matrices}

\author{Xuzhou Zhan}  
\address{Department of Mathematics, Beijing Normal University at Zhuhai, Zhuhai 519087, PR China
}
\email{xzzhan@bnu.edu.cn}

\author{Zixiang Ni}  
\address{Department of Mathematics, Beijing Normal University at Zhuhai, Zhuhai 519087, PR China
}
\email{zxni@mail.bnu.edu.cn}

\author{Yuan Ke}  
\address{Department of Mathematics, Beijing Normal University at Zhuhai, Zhuhai 519087, PR China
}
\email{yke@mail.bnu.edu.cn}

\author{Yongjian Hu$^\ast$}  
\address{Department of Mathematics, Beijing Normal University at Zhuhai, Zhuhai 519087, PR China
}
\email{yongjian@bnu.edu.cn}

\thanks{$^\ast$Corresponding author}


\date{\today}


\begin{abstract}
Building on a recently developed Markov-parameter framework, we establish new inertia and (quasi-)stability characterizations for regular matrix polynomials, dispensing with the monic assumption. In this framework, Markov parameters are redefined through a dominant-subdominant pair of half-degree polynomials via the column-wise Li\'{e}nard-Chipart splitting. The refined inertia representations are expressed in terms of two finite Hankel matrices with rectangular blocks formed from the Markov parameters and a greatest common divisor of the split pair. Moreover, (quasi-)stability is characterized by the positive semidefiniteness and the nullities of these finite Hankel matrices together with the common divisor, and explicit formulas are given for the stability and degeneracy indices. These results also generalize recent work on Hurwitz stability for regular matrix polynomials and on inertia and 
quasi-stability characterizations for monic matrix polynomials.
\end{abstract}

\maketitle

\section{Introduction}\label{SectionIntro}
Let $\C$ and $\R$ be the sets of all complex and real numbers, respectively. Let $\C_+$, $\C_-$ and ${\rm i}\mathbb R$ be the open right half-plane, the open left half-plane and the imaginary axis in $\mathbb C$, respectively. We denote by $\mathbb C^{p\times q}$ the set of all $p\times q$ complex matrices and by $\mathbb C[\lambda]^{p\times p}$ the set of all $p\times p$ matrix polynomials $F(\lambda)$ given as
\begin{equation*}
F(\lambda)=A_{0} \lambda^{n}+A_{1} \lambda^{n-1}+\cdots+A_{n},\ A_k\in \mathbb C^{p\times p},
\end{equation*}
where $A_0$ is called the leading coefficient of $F(\lambda)$, $A_n$ is called the constant term of $F(\lambda)$, and $n$ is called the degree of $F(\lambda)$, denoted by $\deg F(\lambda)$. 
Assume that $F(\lambda)$ is regular, i.e., $\det F(\lambda)$ is not identically zero. 
Recall that a complex
value $\mu$ is called a finite eigenvalue 
of $F(\lambda)$ if $\det F(\mu)=0$. Its algebraic multiplicity, denoted by $n_{\{\mu\}}(F)$, is the multiplicity of $\mu$ as a zero of $\det F(\lambda)$, while its geometric multiplicity is ${\rm dimKer}\,F(\mu)$. An eigenvalue $\mu$ of $F(\lambda)$ is said to be semisimple if its algebraic multiplicity is equal to its geometric multiplicity. For more details of semisimple eigenvalues of matrix polynomials or matrix-valued functions, we refer readers to \cite{LMZ,QCT}. The spectrum of $F(\lambda)$, denoted by $\sigma(F)$, is the set of all eigenvalues of $F(\lambda)$. We denote by $n_{\Omega}(F)$ the number of eigenvalues (counting algebraic multiplicities) of $F(\lambda)$ in a given region $\Omega \subseteq \mathbb{C}$. 

The localization of finite eigenvalues within half-planes plays a critical role in analyzing the stability of differential systems. A regular matrix polynomial $F(\lambda)$ is called Hurwitz stable if $\sigma(F)\subseteq \mathbb C_-$ and is called quasi-stable if $\sigma(F)\subseteq \mathbb C_-\cup {\rm i}\mathbb R$. Further, $F(\lambda)$ is called stable if $F(\lambda)$ is quasi-stable and all eigenvalues of $F(\lambda)$ lying in ${\rm i}\mathbb R$ are semisimple. 
Consider a high-order differential system
\begin{equation*}
A_{0} y^{(n)}(t)+A_{1} y^{(n-1)}(t)+\cdots+A_{n} y(t)=u(t),\quad A_k\in \mathbb C^{p\times p}, \quad A_0 \neq 0_p,
\end{equation*}
where $y(t)$ and $u(t)$ denote the output vector and the control input vector, respectively. The system is stable (respectively, asymptotically stable) if and only if its characteristic matrix polynomial is stable (respectively, Hurwitz stable). 
In practice, stability analysis arises in a broad range of engineering applications, from aeroelastic systems \cite{MDE} to power systems \cite{AM}.
Further, critical phenomena in many engineering systems are governed by characteristic roots on ${\rm i}\mathbb R$. For instance, bifurcations associated with such critical roots occur in drilling vibrations \cite{BMNC}, flutter in aeroelastic and bridge systems \cite{QVP, CCD}, chatter in grinding processes \cite{KJLS} and transonic buffet on aerofoils \cite{CGMT}.
Such phenomena motivate a systematic (quasi-)stability analysis of  the underlying characteristic matrix polynomial.

The quasi-stability of scalar real polynomials has been extensively studied 
(see, e.g., \cite{Asn,Hol,AGT,Dya,Kem}). 
The case of matrix polynomials is more complicated than that of scalar real polynomials, and existing results are relatively limited. For certain classes of matrix polynomials of degree at most three, quasi-stability can be verified directly from the coefficients \cite{MMW,NZ,SW}. 
For general degrees, several types of testing tools are available. 
In parallel with LMI optimization \cite{HAP,HAPS,LPJ} and complex-analytic properties \cite{Hu,ZH}, 
structured matrices such as Bezoutian matrices and Hankel matrices  constitute a unified framework for the stability and spectral localization of regular matrix polynomials. The resulting criteria are direct and can be equivalently reduced to a more computationally efficient test for the definiteness of the associated Hermitian structured matrices. The well-definedness of Anderson-Jury Bezoutian matrices and their variants \cite{LRT,LT82} poses a challenge to their application in stability analysis. Associated with a particular well-defined class of Anderson-Jury Bezoutian matrices, \cite{ZD,ZBH} construct two Hermitian block Hankel matrices of smaller sizes from a sequence of Hermitian Markov parameters, and the stability conditions for monic matrix polynomials in \cite{ZD,ZBH} represent a generalization of classical stability theorems for real polynomials via Markov parameters. 
Further, drawing on the work of Van Barel et al. \cite{BPV} on finite structured matrices, \cite{NewStab} develops an adaptation of the framework in \cite{ZD} to handle regular matrix polynomials whose leading coefficients are not necessarily nonsingular, embracing the structures that naturally arise in differential-algebraic systems and inherently encode their algebraic constraints (see, e.g., \cite{KM}).  

A key difficulty in the general regular case is that, unlike in the monic case, the framework developed in \cite{ZD,ZBH} does not yield the desired sequence of Markov parameters (see Section \ref{Main} for more details). To overcome this difficulty, we adopt the construction proposed in \cite{NewStab}. Specifically, for a nonmonic matrix polynomial $P(\lambda)$ obtained via column reduction, the column-wise Li\'{e}nard-Chipart splitting yields a pair $(P_d(\lambda),P_s(\lambda))$, from which a well-defined sequence of Markov parameters $\mathscr S$ is derived. This sequence, in turn, gives rise to two matrices $\mathbf{H}_{0}^{\mathscr S}$ and $\mathbf{H}_{1}^{\mathscr S}$, whose rectangular Hankel blocks are formed from the Markov parameters. It should be noted that the critical case of eigenvalues on ${\rm i}\mathbb R$ is beyond the scope of \cite{NewStab}, which culminates in a Hurwitz stability criterion. This paper closes the gap by characterizing the (quasi-)stability of regular matrix polynomials.
 Without imposing any Hermitian assumption on $\mathscr S$, we investigate the eigenvalue structure of a greatest common divisor $P_g(\lambda)$ of $P_d(\lambda)$ and $P_s(\lambda)$ for the stability of $P(\lambda)$ (see Lemma \ref{ThmStableSimple}). Under the Hermitian assumption adopted in \cite{NewStab}, we give an improvement of the inertia representation established in \cite[Theorem 4.8]{NewStab} by exploiting the finite Hankel structure of $\mathbf{H}_{0}^{\mathscr S}$ and $\mathbf{H}_{1}^{\mathscr S}$ (see Theorem \ref{ThmInertiaHankelSRMPOriginal}, Corollary \ref{InerH0Ver} and Remark \ref{RemTC}), and establish a connection between the quasi-stability of $P(\lambda)$ and the positive semidefiniteness of these two structured matrices. These results further lead to a stability criterion in terms of the nullities of $\mathbf{H}_{0}^{\mathscr S}$, $\mathbf{H}_{1}^{\mathscr S}$ and $P_g(\lambda)$, together with explicit formulas for the stability index $n_{\mathbb{C}_-}(P)$ and the degeneracy index $n_{\mathrm{i}\mathbb{R}}(P)$ (see Theorem \ref{MarStabHH}). To illustrate the application of Theorem \ref{MarStabHH}, we also provide Example \ref{Exm} to show the stabilization of a third-order descriptor system, by designing a state feedback through the Hermitian structure.

Our main results generalize earlier work in two respects. In the general regular setting, the quasi-stability criterion in Theorem \ref{MarStabHH} yields the Hurwitz stability criterion of \cite[Theorem 4.9]{NewStab} (see Remark \ref{ReductionHurwitz}). More significantly,  when  $P(\lambda)$ is monic, our general framework recovers several results of \cite{ZBH} as special cases. Specifically, the inertia representations in Theorem \ref{ThmInertiaHankelSRMPOriginal} and Corollary \ref{InerH0Ver} coincide with the odd- and even-degree cases of \cite[Theorem 2.4]{ZBH}, respectively (see Remarks \ref{RemOddMonic} and \ref{RemEvenMonic}). Moreover, in Theorem \ref{MarStabHH} the quasi-stability characterization  specializes to \cite[Theorem 3.2]{ZBH}, while the explicit formulas for the stability and degeneracy indices recover \cite[Corollary 3.3]{ZBH} (see Remark \ref{ReductionQuasi}). 

This paper is organized as follows. Our main results (Theorems \ref{ThmInertiaHankelSRMPOriginal} and \ref{MarStabHH}) are presented in Section \ref{Main}. The proofs of Theorems \ref{ThmInertiaHankelSRMPOriginal} and \ref{MarStabHH} are given in Section \ref{Sec3} and Section  \ref{Sec4}, respectively.

\section{Main results}\label{Main}
We begin with some basic concepts and notations. Given a matrix $A\in \mathbb C^{p\times p}$ and two index sets $\mathcal I_r\subseteq \{1,\ldots,p\}$ and $\mathcal I_c\subseteq \{1,\ldots,p\}$, let $A_{[\mathcal I_r]}$  and $A^{[\mathcal I_c]}$ denote the submatrix of $A$ formed by rows of $A$ with indices belonging to $\mathcal I_r$ (in increasing order) and the submatrix of $A$ formed by columns of $A$ with indices belonging to $\mathcal I_c$ (in increasing order), respectively. For simplicity we write $A_{[\mathcal I_r]}^{[\mathcal I_c]}$ for $(A_{[\mathcal I_r]})^{[\mathcal I_c]}$. When $A$ is Hermitian, let $\pi(A),\nu(A),\delta(A)$ stand for the number of positive, negative and zero eigenvalues (counting multiplicities) of $A$, respectively. For $F(\lambda)\in \mathbb C[\lambda]^{p\times p}$, denote by $\mathrm{cdeg}_k F$ the $k$-th column degree of $F(\lambda)$, i.e., the highest degree of all entries of the $k$-th column in $F(\lambda)$. We write $F_{\mathrm{hcdc}}\in\mathbb{C}^{p\times p}$ to stand for the highest-column degree coefficient (HCDC) matrix of $F(\lambda)$, the $k$-th column of which is the coefficient of $\lambda^{\mathrm{cdeg}_k F}$ in the $k$-th column
of $F(\lambda)$. $F(\lambda)$ is called column reduced if $F_{\mathrm{hcdc}}$ is nonsingular (see, e.g., \cite{Kai}). 
For $F(\lambda),\wtilde F(\lambda)\in \mathbb C[\lambda]^{p\times p}$, $L(\lambda)\in \mathbb C[\lambda]^{p\times p}$ is called a common right divisor 
of~$F(\lambda)$ and $\wtilde F(\lambda)$ if
    $L(\lambda)$ is a right  divisor of $F(\lambda)$ (that is, $
        F(\lambda)=M(\lambda)L(\lambda)
    $ holds for some $M(\lambda)\in \mathbb C[\lambda]^{p\times p}$) and $L(\lambda)$ is a right  divisor of
    $\wtilde F(\lambda)$.
  Further, $L(\lambda)$ is called a greatest
    common right divisor (GCRD) of $F(\lambda)$ and $\wtilde F(\lambda)$
    if any other  common right divisor is a right divisor of $L(\lambda)$.  In particular, $F(\lambda)$ and $\wtilde F(\lambda)$ are said to be right coprime if any  
   GCRD of $F(\lambda)$ and $\wtilde F(\lambda)$ is unimodular, i.e., its determinant is a nonzero constant. 

We now briefly describe the overall testing procedure, for which further details on the construction of the Markov parameters can be found in \cite[Steps 1--5]{NewStab}.
Let $f(\lambda)$ be a vector polynomial of degree $n$ as 
\begin{equation*}
f(\lambda)=\alpha_{0} \lambda^{n}+\alpha_{1} \lambda^{n-1}+\cdots+\alpha_{n},\quad  \alpha_0,\ldots,\alpha_n\in \mathbb{C}^{p\times 1}.
\end{equation*}
Via the Li\'{e}nard-Chipart splitting, the even part $f_{e}(\lambda)$ and odd part $f_{o}(\lambda)$ of $f(\lambda)$ are defined as
    \begin{equation*}
  f_{e}(\lambda):=\begin{cases} \sum\limits_{k=0}^\frac n2\alpha_{2k}\lambda^{\frac n2-k}, & \text{if }n \text{ is even,}\\
\sum\limits_{k=0}^\frac {n-1}2 \alpha_{2k+1}\lambda^{\frac {n-1}2-k}, & \text{if }n \text{ is odd,}
\end{cases}
    \quad
  f_{o}(\lambda):=\begin{cases} \sum\limits_{k=1}^\frac n2 \alpha_{2k-1}\lambda^{\frac n2-k}, & \text{if }n \text{ is even,}\\
\sum\limits_{k=0}^\frac {n-1}2 \alpha_{2k}\lambda^{\frac {n-1}2-k}, & \text{if }n \text{ is odd.}
  \end{cases}
\end{equation*}

Given a regular matrix polynomial $F(\lambda)$ of nonzero degree, it can be transformed into a column reduced matrix polynomial $P(\lambda)=F(\lambda)U(\lambda)$ with a unimodular matrix polynomial $U(\lambda)$. The so-called column reduction approach, preserving the spectrum of $F(\lambda)$, can be fulfilled via several fast algorithms (see, e.g., Las Vegas randomized algorithms \cite{GJV} and deterministic algorithms \cite{NRS,GSSV,LNZ}).
Moreover, we may assume that $P(\lambda)\in \mathbb C[\lambda]^{p\times p}$ of nonzero degree satisfies that
\begin{equation}\label{P}
P_{\rm hcdc}\ \mbox{\rm is nonsingular and upper triangular.} 
\end{equation}
Indeed, with a QR decomposition $P_{\rm hcdc}=QR$, one can replace $P(\lambda)$ by $Q^*P(\lambda)$. This preprocessing leaves the eigenvalues and the column degrees of $P(\lambda)$ invariant and its stability unaffected. 
We perform the column-wise Li\'{e}nard-Chipart splitting on $P(\lambda)$ 
in \ref{step1}.

\begin{enumerate}[label=\textbf{Step \arabic*}, start=1, align=left, leftmargin=*] 
\item \label{step1}
We apply the Li\'{e}nard-Chipart splitting independently to each column $f_k(\lambda)$ of $P(\lambda)$, dividing into the even part $f_k^e(\lambda)$ and the odd part $f_k^o(\lambda)$.
Define a pair of matrix polynomials 
\begin{equation*}
P_d(\lambda):=\begin{bmatrix}
    d_1(\lambda)& \cdots& d_p(\lambda)
\end{bmatrix}\in \mathbb C[\lambda]^{p\times p},\quad P_s(\lambda):=\begin{bmatrix} s_1(\lambda)& \cdots& s_p(\lambda)\end{bmatrix}\in \mathbb C[\lambda]^{p\times p},
\end{equation*}
where
\begin{equation}\label{dksk}d_k(\lambda):=\begin{cases}f_{k}^e(\lambda), &\text{if }\operatorname{cdeg}_kP \text{ is even,}\\f_{k}^o(\lambda), &\text{if }\operatorname{cdeg}_kP \text{ is odd,}\end{cases}\quad s_k(\lambda):=\begin{cases}\lambda f_{k}^o(\lambda), &\text{if }\operatorname{cdeg}_kP \text{ is even,}\\f_{k}^e(\lambda),& \text{if }\operatorname{cdeg}_kP \text{ is odd.}\end{cases}\end{equation}
\end{enumerate}

Obviously, the 
pair $(P_d(\lambda), P_s(\lambda))$ is uniquely determined by $P(\lambda)$ via $
P(\lambda)=D(\lambda)+S(\lambda),
$
where
\begin{align}
& D(\lambda):=P_d(\lambda^2)\alpha(\lambda)\in \mathbb C[\lambda]^{p\times p},\quad S(\lambda):=\lambda^{-1} P_s(\lambda^2)\alpha(\lambda)\in \mathbb C[\lambda]^{p\times p}, \label{DS} \\
& \alpha(\lambda):={\rm diag}(\lambda^{a_1},\ldots,\lambda^{a_p}),
\quad  
a_k:=\begin{cases}
0, & {\rm cdeg}_k P {\rm\ is\ even},\\
1, & {\rm cdeg}_k P {\rm\ is\ odd}.
\end{cases} \label{alphaz}
\end{align}
Then $P_d(\lambda)$ and $P_s(\lambda)$ are called the dominant and subdominant parts, respectively, of $P(\lambda)$.  
In particular when $F(\lambda)$ is monic and so is $P(\lambda)$, the relation between the pair $(P_d(\lambda),P_s(\lambda))$ and the pair $(P_e(\lambda),P_o(\lambda))$ with the even part $P_e(\lambda)$ and odd part $P_o(\lambda)$  of $P(\lambda)$ (see \cite[Definition 2.1]{ZD}) is as follows: 
\begin{equation}\label{PePo}
P_d(\lambda)=\begin{cases}
P_e(\lambda), & \mbox{if }\deg P\mbox{ is even},\\
P_o(\lambda), & \mbox{if }\deg P\mbox{ is odd},
 \end{cases}\quad
 P_s(\lambda)=\begin{cases}
\lambda P_o(\lambda), & \mbox{if }\deg P\mbox{ is even},\\
P_e(\lambda), & \mbox{if }\deg P\mbox{ is odd}.
 \end{cases}
\end{equation}
For the general regular case,  neither $P_e(\lambda)$ nor $P_o(\lambda)$ is guaranteed to be regular. Consequently, the rational matrices
$P_o(\lambda)\cdot P_e(\lambda)^{-1}$ and $P_e(\lambda)\cdot P_o(\lambda)^{-1}$ may not be well-defined, let alone the corresponding sequence of Markov parameters defined in \cite[Definition 2.2]{ZD}. 
In contrast, the pair $(P_d(\lambda),P_s(\lambda))$ generated by the column-wise Li\'{e}nard-Chipart splitting avoids these difficulties. 
\begin{enumerate}[label=\textbf{Step \arabic*}, start=2, align=left]
\item \label{step2}
From the pair $(P_d(\lambda),P_s(\lambda))$ we construct the sequence of Markov parameters of $P(\lambda)$ as follows. 
Since $P_d(\lambda)$ is column reduced and thus regular, 
we subsequently construct a well-defined $p\times p$ rational matrix
$$R_P(\lambda)\coloneqq P_{s}(\lambda)(P_{d}(\lambda))^{-1}.
$$
A comparison of the column degrees of $P_d(\lambda)$ and $P_s(\lambda)$ yields that  $R_P(\lambda)$ is proper (that is,  
$
\lim \limits_{\lambda\rightarrow \infty} R_P(\lambda)$ is a constant matrix). Hence
   $R_P(\lambda)$ admits the Laurent expansion
    \begin{equation}\label{RPMarkov}
R_P(\lambda)=\sum_{k=0}^{\infty} (-1)^{k}\lambda^{-k}{\bf s}_k,\quad \lambda\rightarrow \infty. 
    \end{equation}
 We refer the reader to \cite[Algorithm 1]{NewStab} for the iterative computation of $\mathbf{s}_k$. Define $\mathscr S:=({\bf s}_k)_{k=0}^{l}$ to be the sequence of
    Markov parameters 
of~$P(\lambda)$, where 
$$
l:=\begin{cases}
2\left\lfloor\frac {\deg P} 2\right\rfloor-1, & \mbox{\rm all}\ {\rm cdeg}_j P\ \mbox{\rm are even},  \\[1.8mm]
2\left\lfloor\frac {\deg P} 2\right\rfloor, & {\rm else}.
\end{cases}
$$ 
\end{enumerate}
\begin{enumerate}[label=\textbf{Step \arabic*}, start=3, align=left, leftmargin=*]
\item \label{step3} 
Construct two Hermitian block matrices
$$\mathbf{H}_0^{\mathscr S}:=(\wtilde{\bf h}_{i,j})_{i,j=0}^{l-\lfloor \frac{\deg P}2\rfloor},\qquad \mathbf{H}_1^{\mathscr S}:=({\bf h}_{i,j})_{i,j=0}^{\lfloor \frac{\deg P}2\rfloor-1},$$
where  $\wtilde{\bf h}_{i,j}:={({\bf s}_{i+j})}_{[\wtilde{\mathcal I}_i]}^{[\wtilde{\mathcal I}_j]}$ and ${\bf h}_{i,j}:={({\bf s}_{i+j+1})}_{[\mathcal I_i]}^{[\mathcal I_j]}$ are labeled by the index sets
\begin{align*}
\mathcal{I}_i:&= \{k :i<\mathrm{cdeg}_k P_d\},\quad \mathcal I_i^e:=\{k\in\mathcal{I}_i : {\rm cdeg}_kP  {\rm\ is\ even}\},\\
\mathcal I_i^o:&=\{k\in\mathcal{I}_i :\ {\rm cdeg}_kP  {\rm\ is\ odd}\},\quad i=-1,\ldots,\deg P_d,\\
\wtilde {\mathcal I}_j:&=\mathcal I_j^e\cup \mathcal I_{j-1}^o,
\quad j=0,\ldots,\deg P_d.
\end{align*}
\end{enumerate}

By exploiting the finite Hankel structure in $\mathbf{H}_0^{\mathscr S}$ and 
$\mathbf{H}_1^{\mathscr S}$ (see Proposition~\ref{H0H1Hrel}), we first count the eigenvalues of $P(\lambda)$ located in the complex half-planes separated by ${\rm i}\mathbb R$. Here we inherit the assumption in \cite{NewStab} that requires $\mathscr S$ to be Hermitian, that is, each ${\bf s}_k$ is Hermitian for $k=0,\ldots,l$.

\begin{theorem}\label{ThmInertiaHankelSRMPOriginal}
Let $P(\lambda)\in\mathbb C[\lambda]^{p\times p}$ be given as in \eqref{P} with Hermitian sequence of Markov parameters $\mathscr S$. Then, 
\begin{align*}
      n_{\mathbb{C}_+}(P)&=\nu(\mathbf{H}_0^{\mathscr S})+\nu({\mathbf{H}}^{\mathscr S}_{1}) +\delta(\mathbf{H}_1^{\mathscr{S}})-n_{(-\infty,0]}(P_g),   \\
     n_{\mathbb{C}_-}(P)&=\pi( \mathbf{H}^{\mathscr S}_{0})+\pi({\mathbf{H}}^{\mathscr S}_{1}) + \delta(\mathbf{H}_1^{\mathscr{S}})-n_{(-\infty,0]}(P_g),     \\
     n_{\mathrm{i}\mathbb{R}}(P)&=\delta( \mathbf{H}^{\mathscr S}_{0})-\delta({\mathbf{H}}^{\mathscr S}_{1}) +2n_{(-\infty,0]}(P_g),
    \end{align*}
where $P_g(\lambda)$ is a GCRD of $P_d(\lambda)$ and $P_s(\lambda)$.
\end{theorem}

\begin{remark}\label{RemOddMonic}
Under the hypotheses of Theorem \ref{ThmInertiaHankelSRMPOriginal}, let $P(\lambda)$ be monic of degree $2m+1$. By \eqref{PePo}--\eqref{RPMarkov}, the sequence $\mathscr S:=({\bf s}_k)_{k=0}^{2m}$ coincides with the Markov parameter sequence defined in \cite[Definition 2.2 (iii)]{ZD}, as follows from the Laurent expansion
$$
P_{e}(\lambda)(P_{o}(\lambda))^{-1}=\sum_{k=0}^{\infty} (-1)^{k}\lambda^{-k}{\bf s}_k,\quad \lambda\rightarrow \infty. 
$$
Moreover, $\mathcal I_{i}=\wtilde {\mathcal I}_i=\{1,\ldots,p\}$ for $i=0,\ldots,m-1$ with $\wtilde {\mathcal I}_{m}=\{1,\ldots,p\}$, which implies that 
$$
\mathbf{H}_{0}^{\mathscr S}=
({\bf s}_{i+j})_{i,j=0}^{m},\quad  \mathbf{H}_{1}^{\mathscr S}=({\bf s}_{i+j+1})_{i,j=0}^{m-1}. 
$$
Consequently, when $P(\lambda)$ is monic of odd degree, Theorem \ref{ThmInertiaHankelSRMPOriginal} reduces to \cite[Theorem 2.4]{ZBH}. The corresponding extension for even-degree matrix polynomials is established in Corollary \ref{InerH0Ver} (see Remark \ref{RemEvenMonic}). 
\end{remark}

With Theorem \ref{ThmInertiaHankelSRMPOriginal} at hand, we are now in a position to characterize the (quasi-)stability of  regular matrix polynomials.

\begin{theorem}\label{MarStabHH}
 Under the hypotheses of Theorem \ref{ThmInertiaHankelSRMPOriginal}, $P(\lambda)$ is quasi-stable if and only if the following statements hold simultaneously:
\begin{enumerate}
\item[{\rm (i)}] $\mathbf{H}_{0}^{\mathscr S}$ and $\mathbf{H}_1^{\mathscr S}$ are both positive semidefinite;
\item[{\rm (ii)}] $\sigma(P_g)\subseteq (-\infty,0]$.
\end{enumerate}
In this case,
\begin{equation}\label{QuasiRank}
n_{\mathbb{C}_-}(P)={\rm rank}\,\mathbf{H}_{0}^{\mathscr S}+{\rm rank}\,\mathbf{H}^{\mathscr S}_{1},\quad
n_{\mathrm{i}\mathbb{R}}(P)={\rm dimKer}\,\mathbf{H}_{0}^{\mathscr S}+{\rm dimKer}\,\mathbf{H}^{\mathscr S}_{1}.
\end{equation}
Further, $P(\lambda)$ is stable if and only if the conditions {\rm (i)}--{\rm (ii)} hold and
\begin{equation}\label{StatementIII-IV}\displaystyle {\rm dimKer}\,\mathbf{H}_1^{\mathscr S}={\rm dimKer}\,{\mathbf{H}_{0}^{\mathscr S}}+2{\rm dimKer}\,P_g(0)-{\rm dimKer}\,P(0)=\sum\limits_{\mu\in\sigma(P_g)}{\rm dimKer}\,P_g(\mu). \end{equation}
\end{theorem}

\begin{remark}\label{ReductionQuasi}
Under the hypotheses of Theorem \ref{MarStabHH}, we set  $P(\lambda)$ to be monic of degree $2m$. By \eqref{PePo}--\eqref{RPMarkov}, the sequence $\mathscr S:=({\bf s}_k)_{k=0}^{2m-1}$ coincides with the Markov parameter sequence defined in \cite[Definition 2.2 (i)]{ZD}, as follows from the Laurent expansion
$$
P_{o}(\lambda)(P_{e}(\lambda))^{-1}=\sum_{k=0}^{\infty} (-1)^{k}\lambda^{-(k+1)}{\bf s}_k,\quad \lambda\rightarrow \infty. 
$$
Moreover, $\mathcal I_{i}=\wtilde {\mathcal I}_i=\{1,\ldots,p\}$ for $i=0,\ldots,m-1$, which implies that 
\begin{equation}\label{H01s}
\mathbf{H}_{0}^{\mathscr S}=
({\bf s}_{i+j})_{i,j=0}^{m-1},\quad
\mathbf{H}_{1}^{\mathscr S}=({\bf s}_{i+j+1})_{i,j=0}^{m-1}. 
\end{equation}
For a GCRD $\wtilde P(\lambda)$ of $P_e(\lambda)$ and $P_o(\lambda)$, 
$P_g(\lambda)$ divides $\lambda \wtilde P(\lambda)$ and, on the other hand, is divisible by $\wtilde P(\lambda)$. It follows that the statement (ii) is equivalent to $\sigma(\wtilde P)\subseteq (-\infty,0]$. Therefore,  
the quasi-stability criterion in Theorem  \ref{MarStabHH} reduces to \cite[Theorem 3.2]{ZBH}, while the corresponding formulas for the stability index $n_{\mathbb{C}_-}(P)$ and the degeneracy index $n_{\mathrm{i}\mathbb{R}}(P)$ coincide with those in \cite[Corollary 3.3]{ZBH}.
The same conclusions hold as well for $\deg P=2m+1$, as follows from Remark \ref{RemOddMonic}.   
\end{remark}

\begin{remark}\label{ReductionHurwitz}
Under the hypotheses of Theorem \ref{MarStabHH}, suppose that $\mathbf{H}_0^{\mathscr S}$ and $\mathbf{H}_1^{\mathscr S}$ are both positive definite. Thus $\delta(\mathbf{H}_1^{\mathscr S})=0$, which implies that $\sigma(P_g)=\varnothing\subseteq(-\infty,0]$ (see \eqref{H1Pg} in the proof of Theorem \ref{ThmInertiaHankelSRMPOriginal}). By Theorem \ref{MarStabHH}, $P(\lambda)$ is quasi-stable and $$n_{\mathrm{i}\mathbb{R}}(P)={\rm dimKer}\,\mathbf{H}_{0}^{\mathscr S}+{\rm dimKer}\,\mathbf{H}^{\mathscr S}_{1}=0,$$ which implies that $P(\lambda)$ is Hurwitz stable.
Conversely, let $P(\lambda)$ be Hurwitz stable. Theorem \ref{MarStabHH} implies the positive semidefiniteness of both matrices $\mathbf{H}_0^{\mathscr S}$ and $\mathbf{H}_1^{\mathscr S}$, and hence their positive definiteness by the equation $${\rm dimKer}\,\mathbf{H}_{0}^{\mathscr S}+{\rm dimKer}\,\mathbf{H}^{\mathscr S}_{1}=n_{\mathrm{i}\mathbb{R}}(P)=0.$$  Therefore, the quasi-stability criterion in Theorem \ref{MarStabHH} yields \cite[Theorem 4.9]{NewStab}.
\end{remark}
 
\section{Proof of Theorem \ref{ThmInertiaHankelSRMPOriginal}}\label{Sec3}

We begin with the definition of finite Hankel matrices.
Assume that a $p\times p$ proper rational matrix $R(\lambda)$ admits the Laurent series
\begin{equation*}\label{LaurentSeriesRsp}
       R(\lambda)={\bf r}_{-1}+\sum_{j=0}^{\infty} \frac{{\bf r}_j}{\lambda^{j+1}},\quad \lambda\rightarrow \infty.
     \end{equation*}
Define an infinite block Hankel matrix associated with~$R(\lambda)$ as
$
\mathscr{H}_{\infty}(R):=({\bf r}_{i+j})_{i,j=0}^{\infty}.
$
Let $R(\lambda)$ be symmetric with respect to $\mathbb{R}$, that is, it obeys $R(\lambda)=R(\bar \lambda)^*$ for all $\lambda\in\mathbb C$ except the poles of the entries of $R(\lambda)$. 
Then, $R(\lambda)$ admits the following right matrix fraction description
\begin{equation*}\label{Matrixfrac}
R(\lambda)=N(\lambda)(D(\lambda))^{-1},
\end{equation*}
where $D(\lambda)$ is column reduced. 
Define
$
\mathcal I(D):=\{jp+i: 1\leq i\leq p, 0\leq j<\mathrm{cdeg}_i D\}.
$
A submatrix $\mathbf{H}(N,D)$ of $\mathscr{H}_{\infty}(R)$ defined by 
$$
{\mathbf{H}}(N,D):=\mathscr{H}_{\infty}(R)_{[\mathcal I(D)]}^{[\mathcal I(D)]}\in \mathbb C^{\deg \det  D \times \deg \det D}
$$
is called the finite Hankel matrix associated with the pair~$(D(\lambda),N(\lambda))$. 
Clearly, ${\mathbf{H}}(N,D)$ is a Hermitian matrix. For the definition in a more general setting without the symmetric assumption on $R(\lambda)$, along with its differences from and connections with the version of Van Barel et al. \cite{BPV}, we refer the reader to \cite[Section 3]{NewStab}. The following proposition reveals a coincidence between the nullity of finite Hankel matrices and the degree of the determinant of any GCRD of the associated polynomial pair.

\begin{proposition}\label{Lem_dim1}
Let $R(\lambda) = N(\lambda)D(\lambda)^{-1}$ be a $p\times p$ proper rational matrix that is symmetric with respect to $\mathbb{R}$, where $D(\lambda), N(\lambda) \in \mathbb{C}[\lambda]^{p\times p}$, $D(\lambda)$ is column reduced, $D_{\rm hcdc}$ is upper triangular and $\deg D \geq 1$. Then
$
{\rm dimKer}\,\mathbf{H}(N,D)=\deg \det G(\lambda)
$,
where $G(\lambda)$ is a GCRD of $D(\lambda)$ and $N(\lambda)$. In particular, $\mathbf{H}(N,D)$ is nonsingular if and only if $D(\lambda)$ and $N(\lambda)$ are right coprime.
\end{proposition}

\begin{proof}  
Given a matrix polynomial~$F(\lambda)=\sum_{k=0}^n A_k \lambda^{n-k}\in\mathbb C[\lambda]^{p\times p}$,
define $F^{\vee}(\lambda),\ \overline{F}(\lambda)\in\mathbb C[\lambda]^{p\times p}$ by
\begin{equation*}
F^{\vee}(\lambda)\coloneqq\sum_{k=0}^n A^*_k \lambda^{n-k},\quad \overline{F}(\lambda)\coloneqq\sum_{k=0}^n \overline{A_k} \lambda^{n-k}.
\end{equation*}
In view of \cite[Lemma 14, Definition 15]{BPV1999}, there exists a unimodular matrix polynomial $U(\lambda)$ such that $P(\lambda)=D(\lambda)U(\lambda)$ is the Popov canonical form of $D(\lambda)$, i.e., $P(\lambda)$ and $P^{\vee}(\lambda)$ are both column reduced with $P_{\mathrm{hcdc}}$ being unit upper triangular and $(P^{\vee})_{\mathrm{hcdc}}=I_p$. Denote by $C_\infty(P)$ the infinite companion matrix of $P(\lambda)$ (see \cite[Definition 20]{BPV1999}).
By \cite[Theorem 8]{BPV1999}, we have
$
C_{\infty}(\overline{P})^T=C_{\infty}(P)^*.
$
Then, due to \cite[Propositions 3.1 and 3.3]{NewStab}, we have 
\begin{equation}\label{HCHC}
\mathscr{H}_{\infty}(R)
=C_{\infty}\big(\overline{P}\big)^T 
\mathbf{H}(N,D)
C_{\infty}(P)=C_{\infty}(P )^*
\mathbf{H}(N,D)
C_{\infty}(P).
\end{equation} 
In view of \cite[Corollary 4.9]{Fuhr} (see also \cite[Lemma 19]{BPV1999}), 
$${\rm rank}\,C_{\infty}(P)=\deg\det D(\lambda),$$ which means that $C_{\infty}(P)$ has full row rank. Consequently, \eqref{HCHC} yields that 
\begin{equation}\label{rankRH}
{\rm rank}\,\mathscr{H}_{\infty}(R)={\rm rank}\,\mathbf{H}(N,D).
\end{equation}
Write $D(\lambda)=\widetilde{D}(\lambda)G(\lambda)$ and $N(\lambda)=\widetilde{N}(\lambda)G(\lambda)$ for some $\widetilde{D}(\lambda)$, $\widetilde{N}(\lambda)\in \mathbb C[\lambda]^{p\times p}$. 
Let $\widehat{D}(\lambda)=\widetilde{D}(\lambda)V(\lambda)$ be the Popov canonical form of $\widetilde{D}(\lambda)$ for some $V(\lambda)$ and let $\widehat{N}(\lambda):=\widetilde{N}(\lambda)V(\lambda)$. Then $R(\lambda) = \widehat{N}(\lambda)\widehat{D}(\lambda)^{-1}$ with the right coprimeness of $\widehat{D}(\lambda)$ and $\widehat{N}(\lambda)$. 
Consequently, in view of \cite[Theorem 50]{BPV1999},
\begin{equation}\label{rankDD}
{\rm rank}\,\mathscr{H}_{\infty}(R) =  \deg\det \widehat{D}(\lambda)=  \deg\det \widetilde{D}(\lambda).
\end{equation}
A combination of \eqref{rankRH} and \eqref{rankDD} yields that $
{\rm dimKer}\,\mathbf{H}(N,D)=\deg \det G(\lambda)
.$ Further, $\mathbf{H}(N,D)$ is nonsingular if and only if $\deg \det G(\lambda)=0$, i.e., $D(\lambda)$ and $N(\lambda)$ are right coprime.
\end{proof}

\begin{remark}  Proposition \ref{Lem_dim1} extends \cite[Lemma A.2]{ZH}, in which the leading coefficient of $D(\lambda)$ is assumed to be nonsingular. Indeed, under this assumption, $\mathrm{cdeg}_iD=m$ for $i=1,\ldots,p$, and $\mathcal I(D)=\{1,\ldots,mp\}$, where $m=\deg D$. This means that $\mathbf{H}(N,D)$ is the leading $mp\times mp$  submatrix of $\mathscr H_\infty(R)$. 
\end{remark}

For the proof of Theorem \ref{ThmInertiaHankelSRMPOriginal}, a key ingredient is that the block matrices $\mathbf{H}_1^{\mathscr{S}}$ and $\mathbf{H}_0^{\mathscr{S}}$ possess the finite Hankel structure, as established in the following proposition.

\begin{proposition}
\label{H0H1Hrel}
Under the hypotheses of Theorem \ref{ThmInertiaHankelSRMPOriginal}, let
\begin{align}\label{ShiftFdFs}
    &\wtilde{P}_d(\lambda):=P_d(\lambda)\alpha(\lambda)\in\mathbb{C}[\lambda]^{p\times p},\quad\wtilde{P}_s(\lambda):=\lambda^{-1}P_s(\lambda)\alpha(\lambda).
\end{align} Then $\wtilde{P}_s(\lambda)\in\mathbb{C}[\lambda]^{p\times p}$ and
\begin{equation*}
\mathbf{H}_1^{\mathscr{S}}=\mathbf{H}(P_s(-\lambda),P_d(-\lambda)),\quad \mathbf{H}_0^{\mathscr{S}}=\mathbf{H}(-\wtilde{P}_s(-\lambda),\wtilde{P}_d(-\lambda)).
\end{equation*}
    
\end{proposition}

\begin{proof}
By the definitions of $\alpha(\lambda)$ and $P_s(\lambda)$ (see \eqref{dksk} and \eqref{alphaz}), $\lambda$ divides each column of
$P_s(\lambda)\alpha(\lambda)$  regardless of whether its degree is even or odd, ensuring that
$\wtilde{P}_s(\lambda)\in\mathbb{C}[\lambda]^{p\times p}$.
By $\wtilde{P}_d(\lambda)=P_d(\lambda)\alpha(\lambda)$, we have 
$$
\operatorname{cdeg}_k \wtilde{P}_d=
\begin{cases}
\operatorname{cdeg}_k P_d, &\text{ if } \operatorname{cdeg}_k P \text{ is even,}\\
\operatorname{cdeg}_k P_d+1,& \text{ if } \operatorname{cdeg}_k P \text{ is odd,}
\end{cases}
$$
which yields that $$\begin{aligned}\{i: k<\operatorname{cdeg}_i\wtilde P_d\}
&=\{i: \operatorname{cdeg}_iP\ \text{is even},\ k<\operatorname{cdeg}_iP_d\}
\cup\{i: \operatorname{cdeg}_iP\ \text{is odd},\ k-1<\operatorname{cdeg}_iP_d\}\\&=\mathcal{I}^e_k\cup \mathcal{I}^o_{k-1}=\wtilde{\mathcal I}_k.\end{aligned}$$
From the Laurent expansion \eqref{RPMarkov}, we obtain that 
$$P_s(-\lambda)P_d(-\lambda)^{-1}=R_P(-\lambda)={\bf s}_0+\sum_{k=1}^{\infty} \lambda^{-k}{\bf s}_k,\quad -\wtilde{P}_s(-\lambda)\wtilde{P}_d(-\lambda)^{-1}=\lambda^{-1}R_P(-\lambda)=\sum_{k=1}^{\infty} \lambda^{-k}{\bf s}_{k-1}.$$
In view of \cite[Propositions 3.5 and 4.5]{NewStab},
\begin{align}
&\mathbf{H}(P_s(-\lambda),P_d(-\lambda))=({({\bf s}_{i+j+1})}_{[\mathcal I_i]}^{[\mathcal I_j]})_{i,j=0}^{\deg P_d-1}=({{\bf h}_{i,j}})_{i,j=0}^{\lfloor \frac{\deg P}2\rfloor-1}=\mathbf{H}_1^{\mathscr S},\nonumber \\
&\mathbf{H}(-\wtilde{P}_s(-\lambda),\wtilde{P}_d(-\lambda))=({({\bf s}_{i+j})}_{[\wtilde{\mathcal I}_i]}^{[\wtilde{\mathcal I}_j]})_{i,j=0}^{\deg \wtilde P_d-1}. \label{HtildePsd}
\end{align}
In the case that
$P(\lambda)$ contains at least one column of odd degree and $\deg P=2m$, we derive that for $k=1,\ldots,p$,
$$
\operatorname{cdeg}_k P_d=\begin{cases}
    \dfrac{1}{2}\operatorname{cdeg}_k P\leq m, &\text{ if } \operatorname{cdeg}_k P \text{ is even,}\\[3mm]
\dfrac{1}{2}(\operatorname{cdeg}_k P-1)\leq m-1,& \text{ if } \operatorname{cdeg}_k P \text{ is odd.}
\end{cases}
$$
Hence,
 $\wtilde{\mathcal{I}}_m=\mathcal{I}_m^e \cup \mathcal{I}_{m-1}^o=\varnothing$.
Noting that $l-\lfloor \frac{\deg P}2\rfloor=m$ and $\deg \wtilde P_d=m$, it follows from \eqref{HtildePsd} that
$$\mathbf{H}(-\wtilde{P}_s(-\lambda),\wtilde{P}_d(-\lambda))=({({\bf s}_{i+j})}_{[\wtilde{\mathcal I}_i]}^{[\wtilde{\mathcal I}_j]})_{i,j=0}^{m-1}=({({\bf s}_{i+j})}_{[\wtilde{\mathcal I}_i]}^{[\wtilde{\mathcal I}_j]})_{i,j=0}^{m}=({{\wtilde{\bf h}}_{i,j}})_{i,j=0}^{l-\lfloor \frac{\deg P}2\rfloor}=\mathbf{H}_0^{\mathscr S}.$$
Otherwise, 
$
l-\lfloor \frac{\deg P}2\rfloor=\deg \wtilde P_d-1,
$
which follows from \eqref{HtildePsd} that
$$
\mathbf{H}(-\wtilde{P}_s(-\lambda),\wtilde{P}_d(-\lambda))=({{\wtilde{\bf h}}_{i,j}})_{i,j=0}^{l-\lfloor \frac{\deg P}2\rfloor}=\mathbf{H}_0^{\mathscr S}.
$$

\end{proof}

Now we give a proof of Theorem \ref{ThmInertiaHankelSRMPOriginal}.

\begin{proof}[Proof of Theorem \ref{ThmInertiaHankelSRMPOriginal}]
Let $Q(\lambda)=P_g(\lambda^2)\alpha(\lambda)$. Then for $w=r(\cos\theta+{\rm i}\sin\theta)\ (r> 0,\ -\pi\le\theta
<\pi)$, $w\in \sigma(P_g)$ if and only if
$$
w_1=\sqrt{r}(\cos\dfrac{\theta}2+{\rm i}\sin\dfrac{\theta}2),\quad w_2=-\sqrt{r}(\cos\dfrac{\theta}2+{\rm i}\sin\dfrac{\theta}2)
$$
satisfy $w_1,w_2\in\sigma(Q)$. Since $\det Q(\lambda)=\lambda^{\deg\det\alpha}\det P_g(\lambda^2)$,  
$$n_{\{w\}}(P_g)=n_{\{w_1\}}(Q)=n_{\{w_2\}}(Q).$$
Moreover,
$$n_{\{0\}}(Q)=2n_{\{0\}}(P_g)+\deg\det\alpha(\lambda).$$
Note that ${\rm Re}(w_1){\rm Re}(w_2)\le 0$, and the equality holds if and only if ${\rm Re}(w_1)={\rm Re}(w_2)=0$,
or equivalently, $w\in (-\infty,0]$. Then we have
    \begin{equation}\label{nCpnCm}
        n_{\C_+}(Q) = n_{\C_-}(Q), \quad n_{\mathrm{i}\mathbb{R}}(Q) = 2n_{(-\infty, 0]}(P_g) + \deg\det\alpha(\lambda).
    \end{equation}
    Subsequently,
    \begin{equation}\label{nCQdetQPg}
    n_{\C_+}(Q) = \frac{1}{2} \left(\deg\det Q(\lambda) - 2n_{(-\infty, 0]}(P_g) -  \deg\det\alpha(\lambda)\right).
    \end{equation}
    Now, let $D(\lambda)$ and $S(\lambda)$ be defined as in \eqref{DS}, and let $G(\lambda)$ be a GCRD of $D(\lambda)$ and $S(\lambda)$. Analogously to the proof of \cite[Lemma 2.3]{ZBH}, there exist
    $L(\lambda),M(\lambda)\in \mathbb C[\lambda]^{p\times p}$ satisfying 
    \begin{equation}\label{RelationGLPg}
        \lambda G(\lambda)=L(\lambda) Q(\lambda),\quad  M(\lambda) G(\lambda)= Q(\lambda),
   \end{equation}
which yields
 \begin{equation}\label{LMLambdaIp}
L(\lambda)M(\lambda)=M(\lambda)L(\lambda)=\lambda I_p
\end{equation} 
and
$\sigma(L)\cup \sigma(M)\subseteq \{0\}$.
    A combination of \eqref{nCpnCm}, \eqref{RelationGLPg} and \eqref{LMLambdaIp} yields that
    \begin{equation}\label{gammaF2}
        n_{\C_+}(G) = n_{\C_+}(Q)=n_{\C_-}(Q)=n_{\C_-}(G) .
    \end{equation}
   Due to the assumption \eqref{P}, $(P_d)_{\rm hcdc}=P_{\rm hcdc}$ is upper triangular. In view of Propositions \ref{Lem_dim1} and \ref{H0H1Hrel}, 
    \begin{equation}\label{H1Pg} \deg\det P_g(\lambda)=\deg\det P_g(-\lambda) = {\rm dimKer}\,\mathbf{H}(P_s(-\lambda),P_d(-\lambda))=\delta(\mathbf{H}_1^{\mathscr{S}}).\end{equation} 
    It follows that 
    \begin{equation}\label{QH1}
    \deg\det Q(\lambda) = 2\delta(\mathbf{H}_1^{\mathscr{S}}) + \deg\det\alpha(\lambda).    
    \end{equation}
    Combining \eqref{QH1} with \eqref{nCQdetQPg} and \eqref{gammaF2} yields
   \begin{equation}\label{nQH1Pg}
    n_{\C_+}(G)=n_{\C_-}(G)= \delta(\mathbf{H}_1^{\mathscr S}) - n_{(-\infty, 0]}(P_g).
    \end{equation}
     Substituting \eqref{nQH1Pg} into \cite[Theorem 4.8]{NewStab}, we complete the proof of Theorem \ref{ThmInertiaHankelSRMPOriginal}.
\end{proof}

\begin{corollary}\label{InerH0Ver}
Under the hypotheses of Theorem \ref{ThmInertiaHankelSRMPOriginal}, let $\wtilde{P}_d(\lambda)$ and $\wtilde{P}_s(\lambda)$ be given as in \eqref{ShiftFdFs}. 
Then
\begin{align*}
      n_{\mathbb{C}_+}(P)&=\nu(\mathbf{H}_0^{\mathscr S})+\nu({\mathbf{H}}^{\mathscr S}_{1}) +\delta(\mathbf{H}_0^{\mathscr{S}})-n_{(-\infty,0]}(\wtilde{P}_g),   \\
     n_{\mathbb{C}_-}(P)&=\pi( \mathbf{H}^{\mathscr S}_{0})+\pi({\mathbf{H}}^{\mathscr S}_{1}) + \delta(\mathbf{H}_0^{\mathscr{S}})-n_{(-\infty,0]}(\wtilde{P}_g),     \\
     n_{\mathrm{i}\mathbb{R}}(P)&=\delta( \mathbf{H}^{\mathscr S}_{1})-\delta({\mathbf{H}}_0^{\mathscr S}) +2n_{(-\infty,0]}(\wtilde{P}_g),
    \end{align*}   
where $\wtilde{P}_g(\lambda)$ is a GCRD of $\wtilde{P}_d(\lambda)$ and $\wtilde{P}_s(\lambda)$.
 \end{corollary}
\begin{proof}
Due to the assumption \eqref{P}, $(\wtilde{P}_d)_{\rm hcdc}=P_{\rm hcdc}$ is upper triangular. In view of Propositions \ref{Lem_dim1} and \ref{H0H1Hrel}, we have \begin{equation}\label{H0Pg}
\delta({\mathbf{H}}_0^{\mathscr S})={\rm dimKer}\,\mathbf{H}(-\wtilde{P}_s(-\lambda),\wtilde{P}_d(-\lambda))=\deg\det \wtilde{P}_g(-\lambda)=\deg\det \wtilde{P}_g(\lambda).
\end{equation}
Define \begin{equation}\label{beta}
\beta(\lambda):={\rm diag}(b_1(\lambda),\ldots,b_p(\lambda)),
\quad  
b_k(\lambda):=\begin{cases}
\lambda, & {\rm cdeg}_k P {\rm\ is\ even},\\
1, & {\rm cdeg}_k P {\rm\ is\ odd}.
\end{cases}
\end{equation}
Obviously, $\beta(\lambda)\alpha(\lambda)=\alpha(\lambda)\beta(\lambda)=\lambda I_p$. 
Adapted from the proof of \cite[Lemma 2.3]{ZBH}, there exist
    $L_0(\lambda),M_0(\lambda)\in \mathbb C[\lambda]^{p\times p}$ satisfying 
$$P_g(\lambda)\alpha(\lambda)=L_0(\lambda)\wtilde{P}_g(\lambda),\quad \wtilde{P}_g(\lambda)\beta(\lambda)=M_0(\lambda){P}_g(\lambda),$$
which yields that
 \begin{equation*}
L_0(\lambda)M_0(\lambda)=M_0(\lambda)L_0(\lambda)=\lambda I_p
\end{equation*} 
and
$\sigma(L_0)\cup \sigma(M_0)\subseteq \{0\}$. It follows that 
\begin{align}
n_{(-\infty,0]}(\wtilde{P}_g)-n_{(-\infty,0]}(P_g)&=\deg\det \alpha(\lambda)-\deg\det L_0(\lambda) \nonumber\\
&=n_{(-\infty,0]}(\alpha)-n_{(-\infty,0]}(L_0)\nonumber\\
&=\deg\det \wtilde{P}_g(\lambda)-\deg\det P_g(\lambda). \label{PgalphaL0}
\end{align}
Combining \eqref{H1Pg},   \eqref{H0Pg} and \eqref{PgalphaL0}, we obtain that
\begin{equation}\label{KeyIdentity} n_{(-\infty,0]}(\wtilde{P}_g)-n_{(-\infty,0]}(P_g)=\delta(\mathbf{H}_0^{\mathscr S})-\delta(\mathbf{H}_1^{\mathscr S}). \end{equation}
Substituting \eqref{KeyIdentity} into the inertia representation in Theorem \ref{ThmInertiaHankelSRMPOriginal} verifies Corollary \ref{InerH0Ver}.
\end{proof}

\begin{remark}\label{RemEvenMonic}
Under the hypotheses of Theorem \ref{ThmInertiaHankelSRMPOriginal}, let $P(\lambda)$ be monic with $\deg P=2m$. Then, by \eqref{PePo}, $\wtilde{P}_d(\lambda)=P_e(\lambda)$ and $\wtilde{P}_s(\lambda)=P_o(\lambda)$. As can be seen from Remark \ref{ReductionQuasi}, the sequence $\mathscr S:=({\bf s}_k)_{k=0}^{2m-1}$ coincides with the Markov parameter sequence defined in \cite[Definition 2.2 (i)]{ZD}, and \eqref{H01s} holds. Hence, Corollary \ref{InerH0Ver} reduces to \cite[Theorem 2.4]{ZBH} in this case.
\end{remark}

\begin{remark}\label{RemTC}
Combining Theorem \ref{ThmInertiaHankelSRMPOriginal} with Corollary \ref{InerH0Ver} refines the inertia representation established in \cite[Theorem 4.8]{NewStab}. Indeed, the polynomials $P_d(\lambda)$ and $P_s(\lambda)$ (or $\widetilde P_d(\lambda)$ and $\widetilde P_s(\lambda)$, if $P(\lambda)$ has no column of odd degree) have degrees at most half those of $D(\lambda)$ and $S(\lambda)$, respectively. This reduction in degree by at least half can substantially lower the cost of the GCRD computation.
\end{remark}

\section{Proof of Theorem \ref{MarStabHH}}\label{Sec4}
For the proof of Theorem \ref{MarStabHH}, we start with some properties of the semisimple eigenvalues of matrix polynomials. In what follows, we call a matrix polynomial $T(\lambda)=(t_{ij}(\lambda))\in\mathbb{C}[\lambda]^{p\times p}$ upper triangular if $t_{ij}(\lambda)\equiv 0$ for any $i>j$ and write $\mathcal{J}_{\mu}(T):=\{i:\mu\in\sigma(t_{ii}), i=1,\ldots,p\}$.

\begin{proposition}\label{UpperTriangSemiSimpleMu}
Let $T(\lambda):=(t_{ij}(\lambda))\in\mathbb{C}[\lambda]^{p\times p}$ be  regular and upper triangular and let $\mu\in \sigma(T)$. Then $\mu$ is semisimple if and only if the following conditions are satisfied:
\begin{enumerate}
\item[{\rm (i)}] $n_{\{\mu\}}(t_{ii})\leq 1$ for $i=1,\ldots,p$.
\item[{\rm (ii)}] For $i\in \mathcal{J}_{\mu}(T)$,  the $i$-th row $T(\mu)_{[\{i\}]}\in {\rm span}
\{T(\mu)_{[\{j\}]}:j\notin \mathcal{J}_{\mu}(T),j>i \}$.
\end{enumerate}
In this case, there exist a nonsingular upper triangular matrix $P_{\mu}\in\mathbb{C}^{p\times p}$ and an upper triangular matrix polynomial $\wtilde T(\lambda):=(\wtilde t_{ij}(\lambda))\in\mathbb{C}[\lambda]^{p\times p}$ with $\mu \not\in \sigma(\wtilde t_{ii})$ for $i=1,\ldots,p$ such that the equality 
\begin{equation}\label{UpperTriangDecomp}
P_{\mu} T(\lambda)=\Lambda(\lambda)\wtilde T(\lambda)
\end{equation}
holds, where $$\Lambda(\lambda)=\mathrm{diag} ((\lambda-\mu)^{d_1},\ldots, (\lambda-\mu)^{d_p}),\quad d_i=\begin{cases}
0, & i\notin\mathcal{J}_\mu(T),\\
1, & i\in\mathcal{J}_\mu(T).
\end{cases}$$ 
\end{proposition}

\begin{proof}
Denote $s:=|\mathcal{J}_\mu(T)|$ and $k_i:=n_{\{\mu\}}(t_{ii})$ for $i=1,\ldots,p$.

The ``only if'' implication: 
It is clear that 
\begin{equation}\label{nmuTki}
n_{\{\mu\}}(T)=\sum\limits_{i=1}^p k_i\geq \sum\limits_{i=1}^p \min\{1,k_i\}\geq s\geq {\rm dimKer}\,T(\mu), \end{equation}
in which the final inequality is due to the linear independence of the rows $\{T(\mu)_{[\{j\}]}: j\notin \mathcal{J}_{\mu}(T)\}$. Since $\mu\in \sigma(T)$ is semisimple, $n_{\{\mu\}}(T)={\rm dimKer}\,T(\mu)$ and thus the inequalities in the chain \eqref{nmuTki} are saturated.  
This means that
$$\sum\limits_{i=1}^p k_i= \sum\limits_{i=1}^p \min\{1,k_i\},\quad  {\rm dimKer}\,T(\mu)= s, $$
which yields the statement {\rm (i)} and that $T(\mu)_{[\{i\}]}\in {\rm span}
\{T(\mu)_{[\{j\}]}:j\notin \mathcal{J}_{\mu}(T) \}$ for $i\in \mathcal{J}_{\mu}(T)$. 
Then, concerning the upper triangular structure of $T(\lambda)$, we verify the statement {\rm (ii)}.

The ``if'' implication: As in the the proof for the ``only if'' implication, we obtain that
$$n_{\{\mu\}}(T)=\sum\limits_{i=1}^p k_i=s={\rm dimKer}\,T(\mu),$$
in which the second and third equalities are due to the statements (i) and (ii), respectively.
It follows that $\mu$ is semisimple.

To prove \eqref{UpperTriangDecomp}, we rewrite {\rm (ii)} into the equation 
\begin{equation}\label{Ti=Tj}
T(\mu)_{[\{i\}]}=\sum_{j>i,j\notin\mathcal J_\mu(T)}c_{ij}T(\mu)_{[\{j\}]},\quad i\in\mathcal J_\mu(T).
\end{equation}
 Construct a unit upper triangular matrix $P_\mu\in\mathbb C^{p\times p}$ as
$$(P_\mu)_{ij}=\begin{cases}
-c_{ij}, & i<j,i\in \mathcal{J}_{\mu}(T),j \notin \mathcal J_\mu(T),\\ 
1, & i=j,\\
0, & \text{otherwise.}
\end{cases}$$
Then it follows from \eqref{Ti=Tj} that, for $i\in\mathcal J_\mu(T)$,
$$
(P_\mu T(\lambda))_{[\{i\}]}
=T(\lambda)_{[\{i\}]}-\sum_{j>i,\,j\notin\mathcal J_\mu(T)}c_{ij}T(\lambda)_{[\{j\}]}
$$
vanishes at $\lambda=\mu$ and is hence divisible by $\lambda-\mu$. Further, by denoting $P_\mu T(\lambda)=(\what t_{ij}(\lambda))$, we conclude from (i) that 
$$
n_{\{\mu\}}(\what t_{ii})=n_{\{\mu\}}(t_{ii})=\begin{cases}
0, & i\notin\mathcal{J}_\mu(T),\\
1, & i\in\mathcal{J}_\mu(T).
\end{cases}
$$
Thus, we verify \eqref{UpperTriangDecomp}.
\end{proof}

\begin{proposition}\label{LemABCSemiSimple}
Let $A(\lambda)$, $B(\lambda)\in \mathbb C[\lambda]^{p\times p}$ be regular such that $B(\lambda)$ is a right divisor of $A(\lambda)$.
If $\mu\in \sigma(A)$ is semisimple, 
 either $\mu\in \sigma(B)$ is semisimple or $\mu\not\in \sigma(B)$.
\end{proposition}

\begin{proof}
Suppose that
$
A(\lambda)=C(\lambda)B(\lambda)
$
for some $C(\lambda)\in \mathbb C[\lambda]^{p\times p}$. Then
\begin{align*}
n_{\{\mu\}}(B)+n_{\{\mu\}}(C)&=n_{\{\mu\}}(A)={\rm dimKer}\,A(\mu)\\
&\le{\rm dimKer}\,B(\mu)+{\rm dimKer}\,C(\mu)\\
&\le n_{\{\mu\}}(B)+n_{\{\mu\}}(C).
\end{align*}
It follows that the inequalities in the above chain are saturated.  
Thus ${\rm dimKer}\,B(\mu)= n_{\{\mu\}}(B).$
\end{proof}

Now we give a necessary condition for a regular matrix polynomial to be stable. We highlight that the associated sequence of Markov parameters is not necessarily Hermitian in this case.   

\begin{lemma}\label{ThmStableSimple}
Let $P(\lambda)\in \mathbb C[\lambda]^{p\times p}$ satisfy \eqref{P} and let $P_g(\lambda)$ be a GCRD of $P_d(\lambda)$ and $P_s(\lambda)$, where $P_d(\lambda)$ and $P_s(\lambda)$ are the dominant and subdominant parts of $P(\lambda)$, respectively. If $P(\lambda)$ is quasi-stable, $\sigma(P_g)\subseteq (-\infty,0]$. Moreover, if $P(\lambda)$ is stable, each eigenvalue of $P_g(\lambda)$ is semisimple. 
\end{lemma}

\begin{proof}
Note that $P_d(\lambda)$ is regular. As a right divisor of $P_d(\lambda)$, $P_g(\lambda)$ is regular as well. As in the the proof for \cite[Lemma 3.1]{ZBH}, one can show that $\sigma(P_g) \subseteq (-\infty, 0]$.  Indeed, if $a=b^2\in\mathbb{C}$ and $a\in\sigma(P_g)$, then $\pm b\in\sigma(P)$. 
If $a\notin (-\infty,0]$, $\mathrm{Re}(b)\mathrm{Re}(-b)<0$, which contradicts the quasi-stability of $P(\lambda)$.
Combining \eqref{RelationGLPg} and \eqref{LMLambdaIp} with $\sigma(P_g) \subseteq (-\infty, 0]$ yields $\sigma(G) \subseteq \mathrm{i}\mathbb{R}.$ Let $\mu\in\sigma(G)$. Then, due to the stability of $P(\lambda)$, $\mu\in\sigma(P)\cap\mathrm{i}\mathbb{R}$ is semisimple. By Proposition \ref{LemABCSemiSimple}, $\mu\in \sigma(G)$ is semisimple as well. 
For every $\omega\in\sigma(P_g)\setminus\{0\}$, $\omega\in\sigma(P_g)$ is semisimple. In fact, by denoting $\omega=\mu^2$, we derive from \eqref{alphaz}, \eqref{RelationGLPg} and \eqref{LMLambdaIp} that $\mu\in\sigma(G)$ and
$${\rm dimKer}\,P_g(\omega)={\rm dimKer}\,G(\mu)=n_{\{\mu\}}(G)=n_{\{\omega\}}(P_g).$$ Thus, $\omega\in\sigma(P_g)$ is semisimple. 

It remains to consider the case $0\in\sigma(P_g)$.
In view of \cite[Theorem 6.3-2]{Kai}, $P_g(\lambda)$ can be brought to upper triangular form by left multiplication with a unimodular matrix polynomial, which remains a GCRD of $P_d(\lambda)$ and $P_s(\lambda)$ by \cite[pp. 377-378]{Kai}. Therefore, without loss of generality, we may  assume  that $P_g(\lambda)$ is upper triangular, and so is $G(\lambda)$. By Proposition \ref{UpperTriangSemiSimpleMu}, $G(\lambda)=\Lambda(\lambda)\what{G}(\lambda)$, where $\what{G}(\lambda)=(\what{g}_{ii}(\lambda))$ is upper triangular with $0\notin\sigma(\what{g}_{ii})$, and $\Lambda(\lambda):=\mathrm{diag}(\lambda^{d_1},\ldots,\lambda^{d_p})$ with $d_i=1$ if $i\in\mathcal{J}_0(G)$ and $d_i=0$ otherwise. Since the first equality of \eqref{RelationGLPg} holds for some $L(\lambda)\in\mathbb{C}[\lambda]^{p\times p}$, $L(\lambda)$ is upper triangular as well. 
This allows us to rewrite the first equality of \eqref{RelationGLPg} as
\begin{equation}\label{LPgLambdaGbeta}
L(\lambda)P_g(\lambda^2)=\Lambda(\lambda)\what{G}(\lambda)\beta(\lambda),
\end{equation}
where $\beta(\lambda)$ is defined as in \eqref{beta}.
Write $L(\lambda) = (l_{ij}(\lambda))$ and $P_g(\lambda)=(p_{ij}(\lambda))$. By Propositions \ref{UpperTriangSemiSimpleMu}--\ref{LemABCSemiSimple}, $n_{\{0\}}(l_{ii}) \leq 1$ for each $i$. 
Comparing the diagonal entries on both sides of \eqref{LPgLambdaGbeta}, one of the following cases occurs for each $i$:
\begin{enumerate}
\item[{\rm (i)}] If $i\in \mathcal{J}_0(G)$ and $\mathrm{cdeg}_iP$ is even, $n_{\{0\}} (l_{ii})+2n_{\{0\}}(p_{ii})= 2$, which implies $n_{\{0\}} (l_{ii})=0$ and $n_{\{0\}} (p_{ii})= 1$.
\item[{\rm (ii)}] Otherwise, $n_{\{0\}} (l_{ii})+2n_{\{0\}}(p_{ii})\leq 1$, which implies $n_{\{0\}} (p_{ii})= 0$.
\end{enumerate}
In both cases, $n_{\{0\}}(p_{ii})\leq 1,i=1,\ldots,p$ and $\mathcal{J}_0(P_g)=\{i:i \textrm{ satisfies the case (i)}\}$. 
Since $0\in\sigma(P_g)$, $\mathcal{J}_0(P_g) \neq \varnothing$. Hence, for $i \in \mathcal{J}_0(P_g)$,  a comparison of the $i$-th row of both sides of \eqref{LPgLambdaGbeta} yields that 
$$
P_g(0)_{[\{i\}]}=\sum_{j=i+1}^p-\frac{l_{ij}(0)}{l_{ii}(0)}P_g(0)_{[\{j\}]}.$$
Set  $\mathcal{J}_0(P_g):=\{i_t\}_{t=1}^s$ with $i_1>i_2>\cdots>i_s$.
Without difficulty one can prove by induction on $k$, for $k= 1, \dots, s$, that $$
P_g(0)_{[\{i_k\}]}\in\mathrm{span}\{P_g(0)_{[\{j\}]}:j>i_k,j\notin\{i_t\}_{t=1}^{k-1}\}.
$$ 
In view of Proposition \ref{UpperTriangSemiSimpleMu}, $0\in\sigma(P_g)$ is semisimple.
\end{proof}

\begin{remark}
Under the hypotheses of Lemma \ref{ThmStableSimple}, in view of \cite[Theorem 6.3-2]{Kai}, we may choose $P_g(\lambda)$ to be column reduced, since any two GCRDs differ by left multiplication by a unimodular matrix polynomial. Note that
$$
\sum_{k=1}^p {\rm cdeg}_k P_g=\deg \det P_g=\displaystyle\sum\limits_{\mu\in\sigma(P_g)}n_{\{\mu\}}(P_g) \geq  \displaystyle\sum\limits_{\mu\in\sigma(P_g)}{\rm dimKer}\,P_g(\mu).
$$
Therefore, the identity 
\begin{equation}\label{cdegdimKer}
\sum_{k=1}^p {\rm cdeg}_k P_g=\displaystyle\sum\limits_{\mu\in\sigma(P_g)}{\rm dimKer}\,P_g(\mu)
\end{equation}
provides a preliminary test for the stability of $P(\lambda)$. Both \eqref{cdegdimKer} and the condition that all eigenvalues of $P_g(\lambda)$ are semisimple are necessary for the stability of $P(\lambda)$. Thus, if either condition fails, $P(\lambda)$ is necessarily unstable. An advantage of \eqref{cdegdimKer} over the semisimplicity condition is that it can be verified without explicitly computing the algebraic multiplicities of the eigenvalues of $P_g(\lambda)$.
\end{remark}

\begin{proof}[Proof of Theorem \ref{MarStabHH}]
The proof for ``only if'' implication: 
Assume that $P(\lambda)$ is quasi-stable. Lemma \ref{ThmStableSimple} gives the statement {\rm (ii)}. 
A combination of \eqref{H1Pg} and (ii) implies that
$\delta(\mathbf{H}_1^{\mathscr{S}})=\deg\det P_g(\lambda)=n_{(-\infty,0]}(P_g).$
Then, in view of Theorem \ref{ThmInertiaHankelSRMPOriginal}, $n_+(P) =\nu(\mathbf{H}_0^{\mathscr S})+\nu({\mathbf{H}}^{\mathscr S}_{1}).$
Noting that $n_+(P)=0$, we have $\nu(\mathbf{H}_0^{\mathscr S})=0$, and $ \nu({\mathbf{H}}^{\mathscr S}_{1})=0,$
or equivalently, {\rm (i)} holds. We additionally assume that $P(\lambda)$ is stable.
Due to Lemma \ref{ThmStableSimple} again, each eigenvalue of $P_g(\lambda)$ is semisimple. Then, by \eqref{H1Pg}, we have 
\begin{equation}\label{Condition1}{\rm dimKer}\,\mathbf{H}_1^{\mathscr S}=\deg\det P_g=\displaystyle\sum\limits_{\mu\in\sigma(P_g)}n_{\{\mu\}} (P_g)=\displaystyle\sum\limits_{\mu\in\sigma(P_g)}{\rm dimKer}\,P_g(\mu).\end{equation}
Suppose that $G(\lambda)$ is a GCRD of~$D(\lambda)$ and~$S(\lambda)$, where $D(\lambda)$ and~$S(\lambda)$ are given as in \eqref{DS}. 
Let $\wtilde{D}(\lambda):=D(\mathrm{i}\lambda)$, $\wtilde{S}(\lambda):=\mathrm{i}S(\mathrm{i}\lambda)$. Since $P(\lambda)$ satisfies \eqref{P} and $P_{\rm hcdc}=D_{\rm hcdc}$, $D_{\rm hcdc}$ is upper triangular, which implies that $\wtilde{D}_{\rm hcdc}$ is upper triangular. 
Due to Proposition \ref{Lem_dim1}, ${\rm dimKer}\,\mathbf{H}(\wtilde{S},\wtilde{D})=\deg \det G(\lambda)$. 
Then, in view of \cite[Theorem 4.8]{NewStab} and its proof,
\begin{equation}\label{gammaFG}
\begin{aligned}
    n_{\mathrm{i}\mathbb{R}}(P) &= \delta(\mathbf{H}_{0}^{\mathscr S}) + \delta(\mathbf{H}_1^{\mathscr S}) - n_+(G) - n_-(G)\\
    &={\rm dimKer}\,\mathbf{H}(\wtilde{S},\wtilde{D}) - n_+(G) - n_-(G)\\&=n_{\mathrm{i}\mathbb{R}}(G).
\end{aligned}
\end{equation}
Since $\sigma(M)\cup\sigma(\alpha)\subseteq\{0\}$, counting the eigenvalue $0$ in \eqref{RelationGLPg} and comparing degrees yield 
\begin{equation}\label{n0G} 2\deg\det P_g(\lambda)-\deg\det G(\lambda)=2n_{\{0\}}(P_g)-n_{\{0\}}(G). \end{equation} Write $D(\lambda)=D_l(\lambda)G(\lambda)$ and $S(\lambda)=S_l(\lambda)G(\lambda)$. Then $P(\lambda)=(D_l(\lambda)+S_l(\lambda))G(\lambda)$. Hence, by \eqref{gammaFG}, $$n_{\mathrm{i}\mathbb{R}}(D_l+S_l)=n_{\mathrm{i}\mathbb{R}}(P)-n_{\mathrm{i}\mathbb{R}}(G)=0,$$ which gives $n_{\{0\}}(P)=n_{\{0\}}(G)$. 
Together with \eqref{H1Pg}, \eqref{gammaFG} and \eqref{n0G}, we obtain 
\begin{equation}\label{n0PPgdimKerH0H1}n_{\{0\}}(P)=2n_{\{0\}} (P_g)+\mbox{\rm dimKer}\,{\mathbf{H}_{0}^{\mathscr S}}-\mbox{\rm dimKer}\,{\mathbf{H}_{1}^{\mathscr S}}.\end{equation}
Since $P(\lambda)$ is stable, $0\in\sigma(P)$ is semisimple. Further, by Lemma \ref{ThmStableSimple}, each eigenvalue of $P_g(\lambda)$ is semisimple as well.
Hence, \eqref{n0PPgdimKerH0H1} can be rewritten as
\begin{equation}\label{Condition2}
{\rm dimKer}\,\mathbf{H}_1^{\mathscr S}
=2{\rm dimKer}\,P_g(0)+{\rm dimKer}\,{\mathbf{H}_{0}^{\mathscr S}}-{\rm dimKer}\,P(0).
\end{equation}
A combination of \eqref{Condition1} and \eqref{Condition2} gives \eqref{StatementIII-IV}.

The proof for ``if'' implication: 
By Theorem \ref{ThmInertiaHankelSRMPOriginal},
$$n_{\mathbb{C}_+}(P)=\nu(\mathbf{H}_0^{\mathscr S})+\nu(\mathbf{H}_1^{\mathscr S})
+\delta(\mathbf{H}_1^{\mathscr S})-n_{(-\infty,0]}(P_g).$$
By {\rm (i)}, $\nu(\mathbf{H}_0^{\mathscr S})=\nu(\mathbf{H}_1^{\mathscr S})=0$. Moreover, 
$\sigma(P_g)\subseteq(-\infty,0]$ by {\rm (ii)}, so that, in view of \eqref{H1Pg},
$$n_+(P)=\nu(\mathbf{H}_0^{\mathscr S})+\nu({\mathbf{H}}^{\mathscr S}_{1}) +\delta(\mathbf{H}_1^{\mathscr{S}})-n_{(-\infty,0]}(P_g)=0,$$
or equivalently, $P(\lambda)$ is quasi-stable.
From \eqref{StatementIII-IV} one can see that $$\deg\det P_g(\lambda)={\rm dimKer}\,\mathbf{H}_1^{\mathscr S}=\displaystyle\sum\limits_{\mu\in\sigma(P_g)}{\rm dimKer}\,P_g(\mu)\leq\displaystyle\sum\limits_{\mu\in\sigma(P_g)} n_{\{\mu\}}(P_g)=\deg\det P_g(\lambda).$$
One can see that the inequality in the above chain is saturated, which means that 
\begin{equation}\label{ag}
\displaystyle\sum\limits_{\mu\in\sigma(P_g)}{\rm dimKer}\,P_g(\mu)=\displaystyle\sum\limits_{\mu\in\sigma(P_g)} n_{\{\mu\}}(P_g).
\end{equation}
Considering the relation between algebraic and geometric multiplicity of eigenvalues, one can conclude from \eqref{ag} that each eigenvalue of $P_g(\lambda)$ is semisimple. 
Analogous to the proof for ``only if'' implication, one can show that \eqref{n0PPgdimKerH0H1} holds.
By \eqref{StatementIII-IV} and \eqref{n0PPgdimKerH0H1},
\begin{align*}n_{\{0\}}(P)&=2n_{\{0\}} (P_g)+\mbox{\rm dimKer}\,{\mathbf{H}_{0}^{\mathscr S}}-\mbox{\rm dimKer}\,{\mathbf{H}_{1}^{\mathscr S}}\\&=2{\rm dimKer}\,P_g(0)+\mbox{\rm dimKer}\,{\mathbf{H}_{0}^{\mathscr S}}-\mbox{\rm dimKer}\,{\mathbf{H}_{1}^{\mathscr S}}\\&=\mbox{\rm dimKer}\,{P}(0).\end{align*}
Hence, the eigenvalue $0$ of $P(\lambda)$ is semisimple.  A combination of \eqref{RelationGLPg} and \eqref{gammaFG} reveals that, for $\mu\neq 0\in\sigma(P)\cap \mathrm{i}\mathbb{R}$,
$$
n_{\{\mu\}}(P)=n_{\{\mu\}}(G)=n_{\{\mu\}}(P_g(\lambda^2))=n_{\{\mu^{2}\}}(P_g)={\rm dimKer}\,P_g(\mu^{2})={\rm dimKer}\,G(\mu)={\rm dimKer}\,P(\mu),
$$
which means that the eigenvalue $\mu$ of $P(\lambda)$ is semisimple.
Therefore, $P(\lambda)$ is stable.

When $P(\lambda)$ is quasi-stable, the statement (i) holds, which implies that \begin{equation}\label{rankpi}
{\rm rank}\,(\mathbf{H}_0^{\mathscr S})=\pi(\mathbf{H}_0^{\mathscr S}), {\rm rank}\,(\mathbf{H}_1^{\mathscr S})=\pi(\mathbf{H}_1^{\mathscr S}), \mbox{\rm dimKer}\,(\mathbf{H}_0^{\mathscr S})=\delta(\mathbf{H}_0^{\mathscr S}), \mbox{\rm dimKer}\,(\mathbf{H}_1^{\mathscr S})=\delta(\mathbf{H}_1^{\mathscr S}).
\end{equation}
Further, the statement (ii) holds. Then, together with \eqref{H1Pg}, it implies that 
\begin{equation}\label{deltaHn}
\delta(\mathbf{H}_1^{\mathscr{S}})=n_{(-\infty,0]}(P_g).
\end{equation}
Substituting \eqref{rankpi}--\eqref{deltaHn} 
into Theorem \ref{ThmInertiaHankelSRMPOriginal}, we obtain the equation \eqref{QuasiRank}.
\end{proof}

In what follows, we provide a numerical example to illustrate Theorem \ref{MarStabHH}. All numerical experiments were performed in MATLAB R2025a.

\begin{example}\label{Exm}
Consider a third-order differential-algebraic system 
\begin{equation}
    \label{OpenLoopSystem}
    A_3y^{(3)}(t)+A_2\ddot{y}(t)+A_1\dot{y}(t)+A_0y(t)=Bu(t)
\end{equation}
introduced in \cite[Section V]{DY2006} as a test example for eigenstructure assignment,
where
$$A_3=\begin{bmatrix}1&0&0\\0&1&0\\0&0&0\end{bmatrix},\ \ 
A_2=\begin{bmatrix}1&0&0\\0&-1&0\\0&0&1\end{bmatrix},\ \ 
A_1 = \begin{bmatrix}1&0&0\\1&1&1\\0&1&0\end{bmatrix},\ \ 
A_0=\begin{bmatrix}0&10&0\\1&0&0\\0&0&-1\end{bmatrix},\ \  
B=\begin{bmatrix}1&0&0\\0&0&1\\0&1&0\end{bmatrix}.$$ \end{example}
In contrast to \cite{DY2006}, our aim here is to design a stabilization feedback for \eqref{OpenLoopSystem}.
The characteristic matrix polynomial of \eqref{OpenLoopSystem} is
$$F(\lambda)=A_3\lambda^3+A_2\lambda^2+A_1\lambda+A_0.$$
Using MATLAB's \texttt{polyeig} function, we compute the finite eigenvalues of $F(\lambda)$ as
\[
1.7639,\quad 
0.9313,\quad 
0.5667 \pm 1.6369{\rm i}, \quad 
-0.8932 \pm 0.1167{\rm i}, \quad 
-1.0211 \pm 1.2074{\rm i}
\]
along with one infinite eigenvalue, which implies that \eqref{OpenLoopSystem} is not stable.
We design a feedback in the form $u(t)=F_2\ddot{y}(t)+F_1\dot{y}(t)+F_0 y(t)$, where one possible choice of the gain matrices, computed from prescribed Markov parameters and kept small in norm, is
$$
F_2=
\begin{bmatrix}
-2 & -0.02 & 0\\
0 & 0 & 0\\
-0.02 & -1.17 & 0
\end{bmatrix},
\quad
F_1=
\begin{bmatrix}
0.6 & -3.2 & 0\\
0 & 1 & -0.064\\
1 & -1 & 1
\end{bmatrix},
\quad
F_0=
\begin{bmatrix}
-1.184 & 0.328 & 0\\
0 & 0 & -1.125\\
0.96 & -0.34 & 0
\end{bmatrix}.
$$
The closed-loop system becomes
\begin{equation}\label{ClosedLoopSystem}A_3y^{(3)}(t)+(A_2-BF_2)\ddot{y}(t)+(A_1-BF_1)\dot{y}(t)+(A_0-BF_0)y(t)=0,\end{equation}
whose characteristic matrix polynomial 
$$P(\lambda)=A_3\lambda^3+(A_2-BF_2)\lambda^2+(A_1-BF_1)\lambda+(A_0-BF_0)$$
is column reduced.
Via \ref{step1}, we construct a pair of matrix polynomials
$$
P_d(\lambda)=\begin{bmatrix}
\lambda+0.4&3.2&0\\0&\lambda+2&0\\0&0&\lambda+0.125
\end{bmatrix}
,\quad
P_s(\lambda)=\begin{bmatrix}    3\lambda+1.184&0.02\lambda+9.672&0\\0.02\lambda+0.04&0.17\lambda+0.34&0\\0&0&0.064\lambda
\end{bmatrix}.
$$ 
Following \ref{step2}, the Markov parameter sequence $\mathscr S:=({\bf s}_k)_{k=0}^2$ of $P(\lambda)$ is computed as 
$$
{\bf s}_0 = \begin{bmatrix}
3 & 0.02 & 0\\
0.02 & 0.17 & 0\\
0 & 0 & 0.064
\end{bmatrix},\quad
{\bf s}_1 = \begin{bmatrix}
0.016 & -0.032 & 0\\
-0.032 & 0.064 & 0\\
0 & 0 & 0.008
\end{bmatrix},\quad
{\bf s}_2 = \begin{bmatrix}
0.0064 & -0.0128 & 0\\
-0.0128 & 0.0256 & 0\\
0 & 0 & 0.001
\end{bmatrix}. 
$$
Column index sets and shifted column index sets of $P_d(\lambda)$ are calculated 
$$\wtilde{\mathcal I}_{0}=\{1,2,3\},\quad \wtilde{\mathcal I}_{1}=\{1,2\},\quad  \mathcal I_{0}=\{1,2,3\},\quad  \mathcal I_{1}=\emptyset.$$ 
Constructed by \ref{step3}, the associated finite Hankel matrices 
$$\mathbf{H}_0^{\mathscr{S}}=\begin{bmatrix}3&0.02&0&0.016&-0.032\\0.02&0.17&0&-0.032&0.064\\0&0&0.064&0&0\\0.016&-0.032&0&0.0064&-0.0128\\-0.032&0.064&0&-0.0128&0.0256\end{bmatrix},\quad\mathbf{H}_1^{\mathscr{S}}=\begin{bmatrix}0.016 & -0.032 & 0\\
-0.032 & 0.064 & 0\\
0 & 0 & 0.008\end{bmatrix}$$
are positive semidefinite.
Using the \texttt{GCRDr} routine from the publicly available implementation of the algorithm by Noferini and Van Dooren \cite[Section 4]{NV} (available at \url{https://github.com/VanDoorenPaul/Greatest-Common-Divisor}), we obtain a GCRD $P_g(\lambda)$ of $P_d(\lambda)$ and $P_s(\lambda)$ as\footnote{The \texttt{GCRDr} output has been premultiplied by the constant
diagonal matrix $\operatorname{diag}(1,1,\sqrt{5})$.}
\begin{equation*}
  P_g(\lambda) =
  \begin{bmatrix} 0.4\lambda+0.8 & 0.2\lambda+0.4 & 0\\
0 & 0 & 1\\
-1 & 2 & 0 \end{bmatrix}
\end{equation*}
with $\sigma(P_g)=\{-2\}\subseteq(-\infty,0]$. Further,
$${\rm dimKer}\,\mathbf{H}_1^{\mathscr S}=2{\rm dimKer}\,
P_g(0)+\mbox{\rm dimKer}\,{\mathbf{H}_{0}^{\mathscr S}}-\mbox{\rm dimKer}\,(A_0-BF_0)={\rm dimKer}\,P_g(-2)=1.$$
According to Theorem \ref{MarStabHH}, the closed-loop system \eqref{ClosedLoopSystem} is stable, thereby demonstrating the stabilization achieved by the proposed feedback design. 

\begin{figure}
    \centering
    \begin{minipage}[b]{0.3\textwidth}  
        \centering  
        \includegraphics[width=\linewidth]{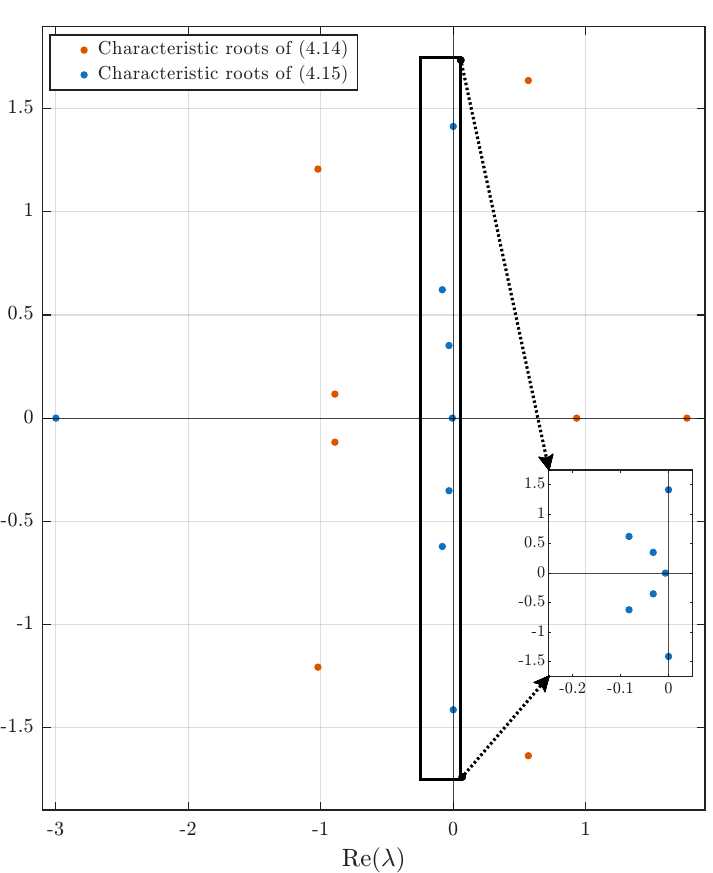}  
        \subcaption{}
        \label{fig1a}
    \end{minipage}
    \hfill
    \begin{minipage}[b]{0.3\textwidth}  
        \centering  \includegraphics[width=\linewidth]{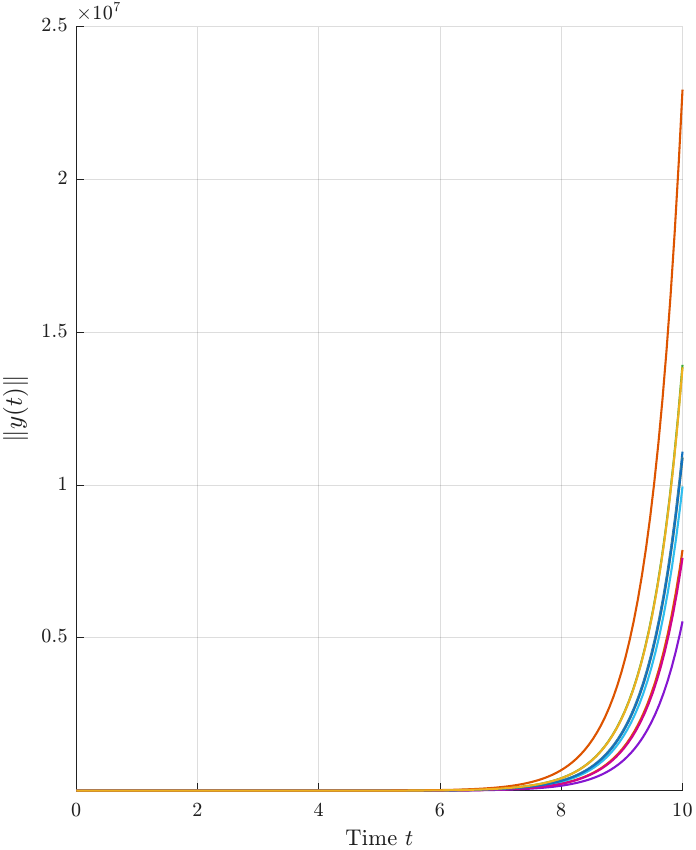}  \subcaption{}
        \label{fig1b}
    \end{minipage}
    \hfill
    \begin{minipage}[b]{0.3\textwidth}
        \centering  \includegraphics[width=\linewidth]{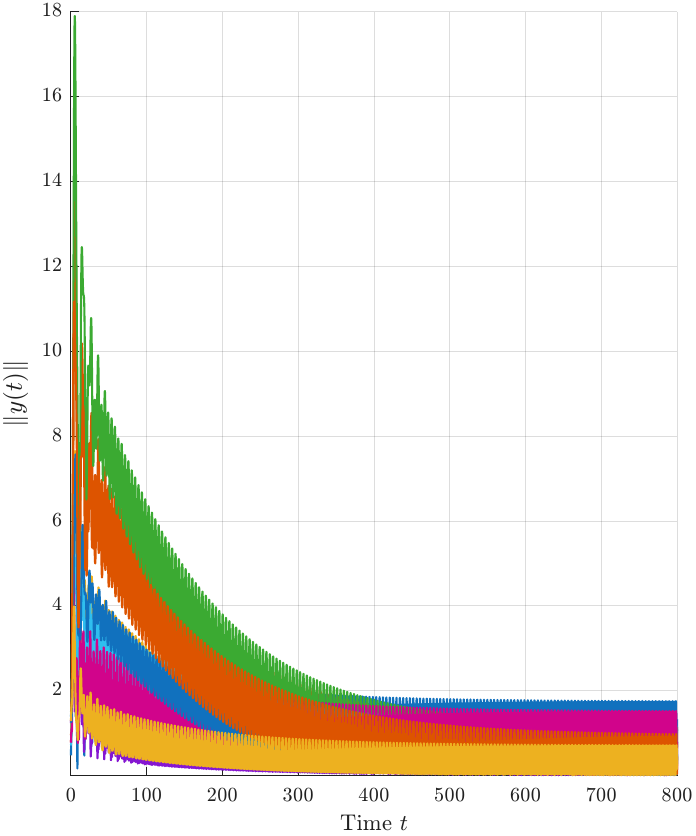}
        \subcaption{}
        \label{fig1c}
    \end{minipage}

    \caption{Fig. \ref{fig1a} compares the characteristic roots of \eqref{OpenLoopSystem} and \eqref{ClosedLoopSystem} in the complex plane, while Figs. \ref{fig1b} and \ref{fig1c} show the corresponding output-norm trajectories $\|y(t)\|_2$ for \eqref{OpenLoopSystem} and \eqref{ClosedLoopSystem}, respectively, under ten  randomly generated  initial conditions.}
    \label{fig1}
\end{figure}

Using MATLAB's \texttt{polyeig} function, we compute the finite eigenvalues of $P(\lambda)$ as
\[
\pm 1.4142{\rm i},\quad
-0.0066,\quad 
-0.0320 \pm 0.3521{\rm i}, \quad 
-0.0824 \pm 0.6224{\rm i}, \quad 
-2.9985
\]
along with one infinite eigenvalue, which is consistent with the stability of \eqref{ClosedLoopSystem}.
We next visualize the dynamics of the open-loop system \eqref{OpenLoopSystem} and the closed-loop system \eqref{ClosedLoopSystem} through numerical simulations. Introducing $z(t)=
\begin{bmatrix}y(t)^{\rm T}&\dot{y}(t)^{\rm T}&\ddot{y}(t)^{\rm T}\end{bmatrix}^{\rm T}$, 
\eqref{OpenLoopSystem} can be rewritten as first-order differential-algebraic system
\begin{equation}\label{FirstOrderDAEExample2}
M\dot{z}(t)=Az(t),
\end{equation}
where $$M=\begin{bmatrix}I_3\\&I_3\\&&A_3\end{bmatrix},\quad A=\begin{bmatrix}&I_3\\&&I_3\\-A_0&-A_1&-A_2\end{bmatrix}.$$
This system \eqref{FirstOrderDAEExample2} is of index-$1$ and solvable via \texttt{ode15s}.
We generate $10$ random tuples $(y(0),\dot{y}(0),\ddot{y}(0))$, where each entry of $y(0)$, $\dot{y}(0)$ and $\ddot{y}(0)$ is independently and uniformly distributed over the interval $(-1,1)$. Since arbitrary choices of these initial values may not satisfy the algebraic constraints of \eqref{FirstOrderDAEExample2}, we employ MATLAB's \texttt{decic} to compute a consistent initial value $z(0)$ for \eqref{FirstOrderDAEExample2} by adjusting the components of $\ddot{y}(0)$ while retaining $y(0)$ and $\dot{y}(0)$. The closed-loop system \eqref{ClosedLoopSystem} is also reformulated as a first-order DAE and solved using \texttt{ode15s} with consistent initial data.
As shown in Fig. \ref{fig1a}, the proposed feedback shifts the characteristic roots of the open-loop system into the closed left half-plane. Further, this stabilization is explicitly reflected in Figs. \ref{fig1b} and \ref{fig1c}: the output-norm trajectories exhibit a clear trend toward divergence for \eqref{OpenLoopSystem} (Fig. \ref{fig1b}), whereas those for \eqref{ClosedLoopSystem} remain bounded throughout the simulated time interval (Fig. \ref{fig1c}).

\section*{Acknowledgement}
The authors are grateful to Professor  Vanni Noferini for valuable insights on this work. The first author was supported by the Scientific Research Fund from the National Natural Science Foundation of China (12401489), the Beijing Natural Science Foundation (1244044) and Beijing Normal University at Zhuhai (111032119).

\bibliographystyle{amsplain}

\end{document}